\documentclass[11pt]{amsart}

\usepackage{amsmath, amssymb, amscd, mathrsfs, url, pinlabel,setspace,hyperref,verbatim}
\usepackage[margin=1.25in,marginparwidth=1in,centering,letterpaper,dvips]{geometry}
\usepackage{color,dcpic,latexsym,graphicx,epstopdf,comment}
\usepackage[all]{xy}
\usepackage{tikz,pgfplots}
\usepackage{tikz-cd,circuitikz}
\usepackage{enumitem,upquote,tabularx,textcomp,setspace,color}
\usepackage{makecell}
\usepackage{caption} 

\usepackage{todonotes}
\pgfplotsset{compat=1.18}

\newtheorem {theorem}{Theorem}

\newtheorem {lemma}[theorem]{Lemma}

\newtheorem {corollary}[theorem]{Corollary}

\numberwithin{equation}{section}
\numberwithin{theorem}{section}

\theoremstyle{definition}
\newtheorem{definition}[theorem]{Definition}

\newcommand{\SFH}{\mathit{SFH}}
\newcommand{\HF}{\widehat{\mathit{HF}}}
\newcommand{\HFK}{\widehat{\mathit{HFK}}}
\newcommand{\SHI}{\mathit{SHI}}
\newcommand{\KHI}{\mathit{KHI}}
\newcommand{\Z}{\mathbb{Z}}
\newcommand{\C}{\mathbb{C}}

\title{Sutured instanton homology is isomorphic to sutured Heegaard Floer homology}

\author{John A. Baldwin}
\address{Department of Mathematics \\Boston College}
\email{john.baldwin@bc.edu}

\author{Zhenkun Li}
\address{Academy of Mathematics and Systems Science\\Chinese Academy of Sciences}
\email{zhenkun@amss.ac.cn}

\author{Steven Sivek}
\address{Department of Mathematics\\Imperial College London}
\email{s.sivek@imperial.ac.uk}

\author{Fan Ye}
\address{School of Mathematical Sciences\\Peking University}
\email{flyye@math.pku.edu.cn}

\makeatletter

\begin{document}

\begin{abstract}
For any balanced sutured manifold $(M,\gamma)$ with $H_2(M;\Z) = 0$, we show that $\SFH(M,\gamma) \cong \SHI(M,\gamma)$ with coefficients in $\C$. This follows mostly from the foundational work in our  manuscript \cite{blsy2026spectral}, but is conditional on  a recent AI-generated result posted to Hexagon by someone else, which shows that a version of our spectral sequence relating knot Floer homology and instanton knot homology collapses, giving  an isomorphism  $\HFK(S^3,K)\cong \KHI(S^3,K)$ over $\C$ for any knot $K\subset S^3$. 
\end{abstract}

\maketitle

\section{Introduction}
The main result of this article is the following theorem relating sutured Heegaard Floer homology \cite{juhasz2006holomorphic} to sutured instanton Floer homology \cite{kronheimer2010knots}.

\begin{theorem} \label{main isomorphism}
    Let $(M,\gamma)$ be a balanced sutured manifold with $H_2(M;\Z)=0$.  Then $\SFH(M,\gamma; \C) \cong \SHI(M,\gamma; \C)$.
\end{theorem}

As a corollary we obtain an isomorphism between Heegaard Floer homology and framed instanton homology for  rational homology 3-spheres.

\begin{corollary} \label{cor}
    If $Y$ is a rational homology 3-sphere then $\HF(Y;\C) \cong I^\#(Y;\C).$
\end{corollary}
\begin{proof}
The Heegaard Floer and framed instanton invariants of a closed 3-manifold $Y$ are isomorphic to the respective sutured invariants of the sutured manifold obtained by removing a 3-ball from $Y$ and decorating the newly formed 2-sphere boundary with a  connected suture. If $Y$ is a rational homology 3-sphere, then this sutured manifold satisfies the hypothesis on second homology in Theorem \ref{main isomorphism}, and the corollary follows.
\end{proof}

Recall that a rational homology 3-sphere $Y$ is called a \emph{Heegaard Floer L-space} if \[\dim_\C \HF(Y;\C) = |H_1(Y;\Z)|,\] and an \emph{instanton L-space} if \[\dim_\C I^\#(Y;\C) = |H_1(Y;\Z)|.\]
Corollary \ref{cor} therefore implies that a Heegaard Floer L-space is also an instanton L-space, and vice versa.  A 3-manifold $Y$ is said to be \emph{$\mathrm{SU}(2)$-abelian} if every homomorphism \[\rho:\pi_1(Y) \to \mathrm{SU}(2)\] has abelian image. Baldwin--Sivek showed  \cite{BS18} that an $\mathrm{SU}(2)$-abelian rational homology 3-sphere $Y$ is an instanton L-space so long as its fundamental group is \emph{cyclically finite}. This technical condition automatically holds, for example, if $H_1(Y)$ is trivial or is cyclic of prime power order. Hence, we have the following corollary (wholly independent of the resolution of the Poincar{\'e} conjecture), which we do not know how to prove in any other way.

\begin{corollary} \label{cor: su2-abelian}
    An $\mathrm{SU}(2)$-abelian rational homology 3-sphere with cyclically finite fundamental group is a Heegaard Floer L-space.
\end{corollary}

\noindent{\bf Human declaration.} No  AI was used  in producing this note. The story is that we recently made public a preliminary version our  manuscript  \cite{blsy2026spectral}, where among other things we establish a spectral sequence from knot Floer homology to instanton knot homology. We did so due to what we believe are valid priority concerns of our more junior co-authors, given that we'd worked on this by entirely human means for over four years (and have given talks on it, have written about it in detail in grant applications, etc.). We knew that our posting would enable people to try and push our results further with AI, but naively did not expect it to happen so quickly. 

Two days after posting our paper on the arXiv, someone posted an 89-page AI-generated paper \cite{2} on Hexagon which purports to upgrade our spectral sequence to an isomorphism between  knot Floer homology and instanton knot homology for knots in $S^3$. We realized the next day that there is a way to use that result together with our previous work on the structure of sutured instanton homology to prove Theorem \ref{main isomorphism}. 

We initially posted a version of this note to Hexagon. That seemed like a suitable place since Theorem \ref{main isomorphism} and its two corollaries are conditional on the AI-generated paper \cite{2}, which we believe no one understands, and which we are reluctant to engage with. For one thing, at least some of us believe that the collapse of the spectral sequence claimed in that paper should follow from what is already in \cite{blsy2026spectral}, together with some algebra, and we plan to pursue this without AI at our own slow pace.

However, since posting to Hexagon, we've had a closer view of the dynamics there, and they've made us increasingly uncomfortable (again, we were naive).  The initial Hexagon post invited a deluge of AI-generated slop racing to answer any and all related questions not already answered in \cite{blsy2026spectral}, and nobody could explain any of it or plausibly vouch for its correctness.  (One such paper was merely one of 24 posted by its contributor that day; another was posted under the name of a Bollywood film character, and contained attribution errors in its abstract.)  In fact, at the time of writing this statement, our note is the only math.GT posting out of the last 50+ which was written entirely by humans.

We figured that our own work was likely to be taken less seriously, or even missed completely, as a result of being adjacent to this distasteful gamification of our field, and so decided that it really belonged on the arXiv after all.  In the meantime, we'll continue to work diligently but at a human pace to complete the work that began with version 1 of \cite{blsy2026spectral}, and we aspire to give the mathematics the written treatment it deserves.

Finally, we would like to draw positive attention to the human-generated paper \cite{xiao} by Xiao, a Ph.D. student at Peking University, who felt rushed to post her paper due to the appearance of \cite{2}.  We regret that this was indirectly caused by our initial posting of \cite{blsy2026spectral} to the arXiv.

\subsection*{Acknowledgements} JAB was supported by a Simons Fellowship and NSF grant DMS-2506250. SS was supported by the Engineering and Physical Sciences Research Council [grant number UKRI1016]. No data were created or analyzed in this work.

\section{Any sutured handlebody appears in the guts of a knot}

Throughout this paper, we will work with coefficients in $\C$ unless stated otherwise. Recent AI-generated work \cite{2} claimed the following.
\begin{theorem}[{\cite[Theorem 1.3]{2} and \cite[Theorem 1.6]{blsy2026spectral}}]\label{thm: HFK-hat = KHI}
	For any knot $K\subset S^3$, and any Alexander grading $i\in\Z$, we have
	\[
		\HFK(S^3,K,i)\cong \KHI(S^3,K,i).
	\]
\end{theorem}
In fact, we will only require the case $i=g(K)$ of Theorem~\ref{thm: HFK-hat = KHI}.

\begin{lemma}\label{lem: SFH = SHI for sutured handlebody}
	For any balanced sutured handlebody $(M,\gamma)$, we have 
	\[
		\mathit{SFH}(M,\gamma) \cong \mathit{SHI}(M,\gamma).
	\]
\end{lemma}
\begin{proof}
	Since $M$ is a handlebody, it embeds into $S^3$. We fix such an embedding and work on $N = S^3 - {\rm int}(M)$. The suture $\gamma$ is also on $\partial N$. We take a not necessarily tight contact structure $\xi$ on $(N,\gamma)$, such that $\partial N$ is convex and $\gamma$ is the dividing curve, which always exists, e.g., by \cite{giroux1991convexite}. Then we take the partial open book decomposition of $\xi$, as in \cite{bs2016instanton}. This gives a construction of $(N,\gamma)$ from a product sutured manifold $(S\times [-1,1],\partial S)$ by attaching a set of contact $2$-handles $c_1,\cdots,c_n$. We may further assume by stabilizing the partial open book that $\partial S$ is connected. Each contact $2$-handle $c_i$ can be viewed dually as a contact $1$-handle $c_i^{\dagger}$ glued to $(M,\gamma)$. Let
	\[
		(M',\gamma') = (M,\gamma)\cup c_1^{\dagger}\cup\cdots\cup c_n^{\dagger}.
	\]
	We know as in \cite[Section 3.2]{bs2016instanton} and \cite[Section 3.3.2]{juhasz2020contact} that gluing contact 1-handles does not change either sutured invariant, so
	\[
		\SHI(M',\gamma') \cong \SHI(M,\gamma)\text{ and }\SFH(M',\gamma') \cong \SFH(M,\gamma).
	\]

Since $S$ has connected boundary, $(M',\gamma')$ is indeed the Seifert surface complement of a knot $K\subset S^3$ with Seifert surface $S$.  Hence by \cite[Proposition 7.11 and proof of Proposition 7.16]{kronheimer2010knots} and \cite[Theorem~1.5]{juhasz2008decomposition},
we know that
	\[
		\mathit{SHI}(M',\gamma') \cong \mathit{SHI}(S^3,K,g(S))\cong \widehat{\mathit{HFK}}(S^3,K,g(S)) \cong \SFH(M',\gamma')
	\]
and we are done.
\end{proof}

\section{Induction on the tunnel number of a balanced sutured manifold}
\begin{definition}\label{defn: tunnel number}
	Suppose $M$ is a connected compact oriented $3$-manifold with boundary $\partial M \neq \emptyset$. Define its {\it tunnel number} $t(M) \geq 0$ to be the minimal number of components of a tangle $(T,\partial{T})\subset (M,\partial M)$, such that $M - N(T)$ is a handlebody. It is a classical result that any such $M$ has a finite tunnel number.
\end{definition}

\begin{theorem}\label{thm: main}
	For any balanced sutured manifold $(M,\gamma)$ with $H_2(M;\Z) = 0$, we have 
	\[
		\SFH(M,\gamma) \cong \SHI(M,\gamma).
	\]
\end{theorem}
\begin{proof}
We perform induction on $t(M)$, as defined in Definition \ref{defn: tunnel number}. The base case $t(M) = 0$ implies that $M$ is a handlebody, so Lemma \ref{lem: SFH = SHI for sutured handlebody} applies.

Assume now that $M$ has tunnel number $k \geq 1$, and that the theorem holds for any sutured manifold with tunnel number $k - 1$.  By definition, there exists a connected tangle $(T,\partial T)\subset (M,\partial M)$, such that $t(N) = k - 1$ where $N = M - {\rm int}(N(T))$.  As in \cite[Section 3.1 and Figure 3]{blsy2026spectral}, we construct sutures $\Gamma_n$ on $N$ as follows: first, we can arrange $T$ so that $T\cap R_{\pm}(\gamma) \neq \emptyset$. Take a meridian $\mu$ of $T$, properly oriented so that $(N,\gamma\cup\mu)$ is a balanced sutured manifold. Take two arcs connecting $\gamma$ and $\mu$, one on $R_+(\gamma\cup\mu)$ and one on $R_-(\gamma\cup\mu)$. Then we take a band sum of $\gamma$ and $\mu$ along the two arcs, and twist the resulting suture along $\mu$ enough times to obtain $\Gamma_n$.

Letting $\mu'$ be a push-off of $\mu$ into the interior of $N$, the surgery exact triangle along $\mu'$ yields the following exact triangle: 
\[
	\xymatrix{
		\mathit{SHI}(-N, -\Gamma_n) \ar[rr] && \mathit{SHI}(-N, -\Gamma_{n+1}) \ar[dl]^{F}\\
		&\mathit{SHI}(-M,-\gamma)\ar[ul]&
	}	
\]
See also \cite[Proposition 4.29]{wang2022cosmetic} or \cite[Equation (3.5)]{blsy2026spectral}.
As in \cite[Lemma~3.22]{liye2022heegaard}, when $n$ is large enough, the map $F$ is surjective. A similar argument shows that its Heegaard Floer analogue is also surjective. As a result, we conclude that
\begin{align*}
		\dim_{\C} \SHI(M,\gamma) &= \dim_{\C} \SHI(-M, - \gamma)\\
		&=  \dim_{\C}\SHI(-N, - \Gamma_{n+1}) - \dim_{\C}\SHI(-N, - \Gamma_{n})\\
		&= \dim_{\C}\SFH(-N, - \Gamma_{n+1}) - \dim_{\C}\SHI(-N, - \Gamma_{n})\\
		&= \dim_{\C} \SFH(-M, - \gamma)\\
		&= \dim_{\C} \SFH(M,\gamma).
\end{align*}
Here the transition from $\SHI$ to $\SFH$ follows from the inductive hypothesis. The fact that $\dim_{\C} \SHI(M,\gamma) = \dim_{\C} \SHI(-M, -\gamma)$ follows from the duality of instanton Floer homology under orientation reversal and the fact that the $\mu(R)$ operators used to define $\SHI$ have isomorphic generalized $\lambda$- and $-\lambda$-eigenspaces for all $\lambda$. Similarly, the equality $\dim_{\C} \SFH(-M, - \gamma)= \dim_{\C} \SFH(M,\gamma)$ follows from duality and spin${}^c$ conjugation in Heegaard Floer homology. This completes the proof.
\end{proof}

\end{document}